\documentclass[11pt]{article}
\usepackage[T1]{fontenc}
\usepackage[utf8]{inputenc}
\usepackage{lmodern,amsmath,amssymb,amsthm,mathtools}
\usepackage[margin=1in]{geometry}
\usepackage{microtype,booktabs,array,enumitem,listings,needspace}
\usepackage{longtable}
\IfFileExists{bbm.sty}{\usepackage{bbm}}{}
\usepackage{todonotes} 
\usepackage[colorlinks=true,linkcolor=blue,citecolor=blue,urlcolor=blue]{hyperref}
\newtheorem{theorem}{Theorem}[section]
\newtheorem{lemma}[theorem]{Lemma}
\newtheorem{proposition}[theorem]{Proposition}
\newtheorem{corollary}[theorem]{Corollary}
\theoremstyle{definition}\newtheorem{definition}[theorem]{Definition}
\newtheorem{example}[theorem]{Example}
\theoremstyle{remark}

\newcommand{\NN}{\mathbb Z_{\ge0}}
\newcommand{\G}{\mathcal G}
\newcommand{\Gm}{\mathcal G^{-}}
\newcommand{\EN}[2]{\operatorname{Nim}_{#1,=#2}}
\newcommand{\MN}[2]{\operatorname{Nim}_{#1,\le #2}}
\newcommand{\SE}[2]{\operatorname{Nim}^{1}_{#1,=#2}}
\newcommand{\SM}[2]{\operatorname{Nim}^{1}_{#1,\le #2}}
\DeclareMathOperator{\mex}{mex}
\DeclareMathOperator{\Opt}{Opt}

\newcommand{\misere}{mis\`ere}
\newcommand{\clP}{\mathsf{Pet}}
\newcommand{\clM}{\mathsf{Miserable}}
\newcommand{\clT}{\mathsf{Tame}}
\newcommand{\clD}{\mathsf{Domestic}}
\ifdefined\mathbbm

\else

\fi

\allowdisplaybreaks
\setlist[enumerate]{itemsep=.35em,topsep=.5em}
\hypersetup{pdftitle={Pet, miserable, tame, and domestic variants of Nim},
pdfauthor={Vladimir Gurvich, Mariya Naumova}}
\title{Pet, miserable, tame, and domestic variants of Nim}
\author{
Vladimir Gurvich\thanks{National Research University Higher School of Economics and RUTCOR, Rutgers University, New Jersey, USA, \texttt{vladimir.gurvich@gmail.com}.}\and
Mariya Naumova\thanks{Rutgers Business School, Rutgers University, Piscataway, NJ, United States, \texttt{mnaumova@business.rutgers.edu}.}
}
\date{\today}

\begin{document}
\maketitle
\begin{abstract}

We consider exact Nim, Moore's Nim, and their slow versions, in which each selected pile is reduced by one token. For each of these four families we characterize all parameters $1\le k\le n$ for which the game is pet, miserable, tame, or domestic. Ordinary exact Nim is pet precisely when $n<2k$, and it is domestic precisely when $n\le2k$ or $k=1$. Moore's Nim is always miserable and is pet precisely when $k=n$. Slow exact Nim is domestic, and in fact pet, precisely when $k=1$ or $k=n$. Slow Moore's Nim is domestic precisely when $k=1$ or $n\le k+1$, and is pet precisely when $k=1$. In all four families domesticity, tameness, and miserability are equivalent. We combine the known positive results with uniform families of positions that exclude domesticity throughout the remaining parameter ranges. We also describe every possible difference between the four classes within these families and give explicit examples, while distinguishing differences that are empty for these families from those that are empty for all impartial games.
\end{abstract}

\begingroup
\small
\noindent\textit{2020 Mathematics Subject Classification.} 91A46.\par
\smallskip
\noindent\textit{Keywords.} Exact Nim, Moore's Nim, slow Nim, normal and
\misere\ play, Sprague--Grundy function, pet games, miserable games,
tame games, domestic games.\par
\endgroup

\section{Introduction}
\label{sec:introduction}

Changing the convention that the last move wins to the convention that the last move loses may substantially change the solution of an impartial game. Classical Nim is a familiar exception: Bouton's description of its normal and \misere\ versions differs only when all nonempty piles contain one token~\cite{B02}. Conway's class of tame games~\cite{C76} and the classes of pet, miserable, and domestic games studied by Gurvich and Ho~\cite{GH18} formalize several ways in which the two conventions can remain closely related. Further results on pet games were obtained by Gurvich and Naumova~\cite{GN24}. We use the definitions and notation of these works and consider four symmetric families of Nim.

In Moore's game $\MN{n}{k}$, introduced in~\cite{M10}, a move strictly reduces at least one and at most $k$ of the $n$ piles, and the reductions need not be equal. For $k=1$ this is classical Nim. Moore characterized the normal losing positions; Jenkyns and Mayberry~\cite{JM80} subsequently studied the positions of SG value one and obtained the SG function when $k=n-1$. In exact Nim $\EN{n}{k}$, introduced by Boros, Gurvich, Ho, Makino, and Mursic~\cite{BGHMM18}, every move strictly reduces exactly $k$ piles. The change from ``at most'' to ``exactly'' also changes the terminal positions: exact Nim terminates as soon as fewer than $k$ piles remain nonempty.

The slow versions, denoted by $\SM{n}{k}$ and $\SE{n}{k}$, require every selected pile to be reduced by exactly one token. Thus a move of slow Moore's Nim selects between one and $k$ nonempty piles, whereas a move of slow exact Nim selects exactly $k$ such piles. Both games were studied by Gurvich, Heubach, Ho, and Chikin~\cite{GHHC20}, who obtained normal and \misere\ SG formulas in several small cases and normal losing-position descriptions for further parameter ranges. The four move rules, including their terminal conditions, are recorded in Table~\ref{tab:rules}.

\begin{table}[htbp]
\centering\small
\caption{The four games. Reductions in the first two rows may be different in different selected piles.}
\label{tab:rules}
\begin{tabular}{@{}lccc@{}}
\toprule
Game & Selected nonempty piles & Reduction in each & Terminal condition\\
\midrule
$\EN{n}{k}$ & exactly $k$ & arbitrary positive & fewer than $k$ positive piles\\
$\MN{n}{k}$ & from $1$ to $k$ & arbitrary positive & all piles empty\\
$\SE{n}{k}$ & exactly $k$ & one & fewer than $k$ positive piles\\
$\SM{n}{k}$ & from $1$ to $k$ & one & all piles empty\\
\bottomrule
\end{tabular}
\end{table}

Gurvich and Ho~\cite{GH18} proved that Moore's Nim is miserable, that exact Nim is pet when $n<2k$ and miserable when $n=2k$, and that slow Moore's Nim is miserable when $k=n$ or $k=n-1$. They also gave individual examples outside the domestic class. The work~\cite{GHHC20} provides, in particular, a non-domestic position in slow exact Nim with three piles and two-pile moves. These results suggest the question of determining the exact parameter ranges, rather than only sufficient conditions or isolated exceptions.

We answer this question by giving the classification in Table~\ref{tab:classification}. The positive assertions include the preceding results, for which we give proofs when they are short and otherwise state explicitly the result being used. The remaining assertions follow from uniform counterexamples. The ordinary exact construction uses positions $(1,2,3^{2k-1})$ for $k\ge2$. The slow exact construction uses $(3,4,5,6^{k-2})$ for $k\ge3$, while the case $k=2$ is covered by $(3,4,6)$. The slow Moore constructions depend on the parity of $k$. Here, and below, an expression $a^r$ inside a position means $r$ coordinates equal to $a$. These constructions exclude domesticity for whole parameter ranges and do not require a formula for the SG function at arbitrary positions.

The class inclusions themselves must be kept separate from their consequences for a particular family. A tame game is always domestic, so a tame but non-domestic example is impossible. On the other hand, domestic but non-tame games and tame but non-miserable games exist in general, although neither distinction occurs among the four families considered here. Section~\ref{sec:differences} makes these statements explicit and gives examples for every distinction that does occur.

\section{Classes of games and the classification theorem}
\label{sec:classes}

We consider locally finite acyclic impartial games, where local finiteness means that the positions reachable from any fixed position form a finite set. A move from $x$ to $y$ is written $x\to y$, and $\Opt(x)$ is the set of immediate options of $x$. A position is terminal if $\Opt(x)=\varnothing$. The normal Sprague--Grundy function is defined by
\begin{equation}\label{eq:normal-mex}
 \G(x)=\mex\{\G(y):y\in\Opt(x)\},
\end{equation}
where $\mex S$ is the least nonnegative integer outside $S$, so $\mex\varnothing=0$. The \misere\ SG function used in~\cite{GH18} has initialization $\Gm(x)=1$ at every terminal position and satisfies the same mex recursion at every nonterminal position. Thus
\begin{equation}\label{eq:misere-mex}
 \Gm(x)=\begin{cases}
 1,&\Opt(x)=\varnothing,\\
 \mex\{\Gm(y):y\in\Opt(x)\},&\Opt(x)\ne\varnothing.
 \end{cases}
\end{equation}
The zero sets of $\G$ and $\Gm$ are the normal and \misere\ $\mathcal P$-positions, respectively. No sum formula for $\Gm$ is assumed.

A position is called an $(i,j)$-position when $(\G(x),\Gm(x))=(i,j)$. We denote the corresponding set by  $V_{i,j}$. The positions in $V_{0,1}\cup V_{1,0}$ are called \emph{swap positions}.

\begin{definition}[\cite{GH18}]\label{def:classes}
A game is \emph{domestic} if it has no $(0,r)$-positions or $(r,0)$-positions with $r\ge2$. It is \emph{tame} if its positions have only the pairs $(0,1)$, $(1,0)$, and $(r,r)$ with $r\ge0$. It is \emph{pet} if only $(0,1)$, $(1,0)$, and $(r,r)$ with $r\ge2$ occur. It is \emph{miserable} if, for every non-swap position, a move to $V_{0,1}$ exists if and only if a move to $V_{1,0}$ exists.
\end{definition}

These are properties of the entire game, including all positions, and not merely of a selected initial position. The inclusions proved in~\cite{GH18} are
\begin{equation}\label{eq:inclusions}
 \clP\subsetneq\clM\subsetneq\clT\subsetneq\clD.
\end{equation}
In particular, a $(0,0)$-position excludes petness, whereas a $(0,r)$- or $(r,0)$-position with $r\ge2$ excludes all four classes. We will use both observations repeatedly.

Throughout, a position in an $n$-pile game is a vector $x\in\NN^n$. Coordinates may be permuted, and inequalities between coordinates will always refer to a nondecreasing representative. The notation $a^0$ means that no coordinate equal to $a$ is included. The following elementary observation permits us to prove negative results at the smallest required number of piles.

\begin{lemma}\label{lem:padding}
For each of the four games and a fixed $k$, adding zero coordinates to a position preserves its normal and \misere\ SG values.
\end{lemma}
\begin{proof}
A zero coordinate cannot be selected by a legal move and remains zero thereafter. Removing all such coordinates identifies the legal options and the terminal positions in the two games. The assertion follows by induction on the total number of tokens from~\eqref{eq:normal-mex} and~\eqref{eq:misere-mex}.
\end{proof}

\begin{theorem}\label{thm:classification}
For $1\le k\le n$, the necessary and sufficient conditions for the four games to be pet and domestic are given in Table~\ref{tab:classification}. In each of these families a game is domestic if and only if it is tame, and if and only if it is miserable.
\end{theorem}

\begin{table}[htbp]
\centering
\caption{Necessary and sufficient conditions. Each condition in the last column characterizes each of the three indicated classes separately.}
\label{tab:classification}
\begin{tabular}{@{}lll@{}}
\toprule
Game & Pet & Miserable, tame, domestic\\
\midrule
$\EN{n}{k}$ & $n<2k$ & $n\le2k$ or $k=1$\\
$\MN{n}{k}$ & $k=n$ & every $1\le k\le n$\\
$\SE{n}{k}$ & $k=1$ or $k=n$ & $k=1$ or $k=n$\\
$\SM{n}{k}$ & $k=1$ & $k=1$ or $n\le k+1$\\
\bottomrule
\end{tabular}
\end{table}

The proof is given separately for the four families in the next four sections. In each case we establish the positive assertions, exhibit a $(0,0)$-position whenever the game is domestic but not pet, and give a forbidden pair throughout every remaining parameter range. Consequently, no converse implication is inferred merely from the inclusions~\eqref{eq:inclusions}.

\section{Exact Nim}
\label{sec:exact}

In the game $\EN{n}{k}$, a move strictly reduces exactly $k$ positive
coordinates of a position $x\in\NN^n$.  In particular, a position is
terminal if and only if it has fewer than $k$ positive coordinates.
The Sprague--Grundy function for $n\le 2k$ was determined in
\cite{BGHMM18}, and Gurvich and Ho \cite{GH18} proved that the game is
pet for $n<2k$ and miserable for $n=2k$.  They also exhibited the
$(0,2)$-position $(1,2,3,3,3)$ in $\EN{5}{2}$.  We extend this obstruction
to every $k\ge2$, which completes the classification for arbitrary $n$
and $k$.

Throughout this section, $h(x)$ denotes the maximum number of moves in
a play starting at $x$.  A position of height one has pair
$(\G,\Gm)=(1,0)$.  Within a position, $a^r$ denotes $r$ coordinates equal
to $a$; coordinates equal to zero may be omitted when their number is
irrelevant.

\begin{lemma}
\label{ex:height-one}
Suppose that $x$ has $m$ positive coordinates, where $k\le m<2k$, and
that
\[
  \sum_i\min(x_i,2)\ge2k.
\]
Then $x$ is movable both to a terminal position and to a position of
height one.  Consequently, $\G(x)\ge2$ and $\Gm(x)\ge2$.
If $x$ has exactly $2k$ positive coordinates and at least one of them
equals $1$, it is also movable to a position of height one.
\end{lemma}

\begin{proof}
Reducing any $k$ positive coordinates to zero leaves fewer than $k$
positive coordinates and gives the first move.  For the second, let
$r=2k-m$ and $s=m-k$.  The displayed inequality implies that at least
$r$ coordinates are at least $2$.  Reduce $r$ such coordinates to $1$
and reduce $s$ other positive coordinates to zero.  This changes exactly
$r+s=k$ coordinates and leaves exactly $k$ positive coordinates,
including a coordinate equal to $1$.  The resulting position has height
one.  The two options have pairs $(0,1)$ and $(1,0)$, respectively,
which proves the inequalities.  Finally, if there are $2k$ positive
coordinates and a coordinate equal to $1$, reduce $k$ other
coordinates to zero, leaving a position of height one.
\end{proof}

The following elementary characterization will be used only on the
boundary with $2k$ positive coordinates.  It is also a consequence of
the formula in \cite{BGHMM18}.

\begin{lemma}
\label{ex:balanced-p}
Let $x_1\le\cdots\le x_{2k}$.  Then $\G(x)=0$ in $\EN{2k}{k}$ if and
only if
\[
  x_1=x_2=\cdots=x_{k+1}.
\]
\end{lemma}

\begin{proof}
Let $\mathcal P$ be the set in the statement.  It contains every
terminal position.  In a nonterminal position of $\mathcal P$, the
minimum is positive and occurs at least $k+1$ times.  Every move reduces
at least one minimum coordinate, while leaving at least one such
coordinate unchanged.  The new minimum is therefore smaller than the
old one and occurs at most $k$ times, so no move stays in $\mathcal P$.
If $x\notin\mathcal P$, its minimum occurs $r\le k$ times.  There are at
least $k$ larger coordinates, and reducing any $k$ of them to the
minimum gives a position of $\mathcal P$.  These two properties
characterize the normal P-positions.
\end{proof}

\begin{lemma}
\label{ex:auxiliary-pairs}
In $\EN{2k}{k}$, let
\[
  C_k=(2^{2k}),\qquad D_k=(2^k,3^k).
\]
Then $C_k$ is a $(0,0)$-position and $D_k$ is a $(1,1)$-position.
Moreover, every position with $2k$ positive coordinates, at least
$k+1$ of which equal $1$, is a $(0,1)$-position.
\end{lemma}

\begin{proof}
First consider a position $u$ satisfying the last condition.
Lemma~\ref{ex:balanced-p} gives $\G(u)=0$.  Every move reduces at
least one coordinate equal to $1$ to zero, leaving a nonterminal position with
fewer than $2k$ positive coordinates.  Such an option has a move to a
terminal position and hence cannot have mis\`ere value $1$.  On the
other hand, $u$ is movable to a position consisting of $k$ coordinates
equal to $1$: reduce to zero all coordinates exceeding $1$ and enough
coordinates equal to $1$ to make a total of $k$.  This option has
mis\`ere value $0$, and therefore $\Gm(u)=1$.

Again, Lemma~\ref{ex:balanced-p} gives $\G(C_k)=0$.  An option of $C_k$
that contains a zero has fewer than $2k$ positive coordinates, while
the $k$ unchanged coordinates equal to $2$ give
$\sum_i\min(x_i,2)\ge2k$.  Its mis\`ere value is positive by
Lemma~\ref{ex:height-one}.  The only option without a zero, up to a
permutation, is $(1^k,2^k)$; it too is movable to a position of height
one.  Thus every option of $C_k$ has positive mis\`ere value, proving
$\Gm(C_k)=0$.

Now consider an option $y$ of $D_k$.  If $y$ contains a zero, its $k$
unchanged positive coordinates are at least $2$, and
Lemma~\ref{ex:height-one} gives $\G(y),\Gm(y)\ge2$.  If $y$ contains
neither zeros nor ones, it must be $C_k$.  In the remaining case, $y$
has $2k$ positive coordinates and between $1$ and $k$ coordinates
equal to $1$.  Reducing $k$ coordinates exceeding $1$ to $1$ gives a
$(0,1)$-position by the first part of the proof, while
Lemma~\ref{ex:height-one} supplies a move to a $(1,0)$-position.
Consequently, both values of $y$ are at least $2$.  Thus $C_k$ is an
option of $D_k$ with pair $(0,0)$, and every other option has both
values at least $2$.  Applying $\mex$ to each coordinate gives the
pair $(1,1)$ for $D_k$.
\end{proof}

\begin{lemma}
\label{ex:misere-zero}
For every $k\ge2$, the position
\[
  A_k=(1^2,2^k,3^{k-1})
\]
has $\Gm(A_k)=0$ in $\EN{2k+1}{k}$.
\end{lemma}

\begin{proof}
We show that every option $y$ of $A_k$ is movable to a position of
height one.  The move to $y$ leaves $k+1$ coordinates unchanged, at
most two of which equal $1$.  Hence
\[
  \sum_i\min(y_i,2)\ge2(k+1)-2=2k.
\]
If $y$ has fewer than $2k$ positive coordinates,
Lemma~\ref{ex:height-one} applies.  If it has exactly $2k$, at most
one of the two original coordinates equal to $1$ has disappeared,
and the last assertion of that lemma applies.

Suppose, finally, that all $2k+1$ coordinates of $y$ are positive.
Neither original coordinate equal to $1$ was changed.  Since there
are only $k-1$ coordinates equal to $3$ in $A_k$, at least one of the
$k$ changed coordinates was equal to $2$ and became $1$.  Thus $y$
has at least three coordinates equal to $1$.  Reduce $k$
coordinates to zero, retaining three coordinates equal to $1$ and any
$k-2$ other positive coordinates.  The resulting position $z$ is
nonterminal, but
\[
  \sum_i\min(z_i,2)\le3+2(k-2)=2k-1.
\]
Two successive moves would require $2k$ reductions, with a coordinate
available for at most $\min(z_i,2)$ of them, so $h(z)=1$.
We have proved that every option of $A_k$ has an option of mis\`ere
value $0$ and therefore has positive mis\`ere value itself.  It follows
that $\Gm(A_k)=0$.
\end{proof}

\begin{proposition}
\label{ex:obstruction}
For every $k\ge2$, the position
\[
  X_k=(1,2,3^{2k-1})
\]
in $\EN{2k+1}{k}$ satisfies
\[
  \G(X_k)=0,\qquad \Gm(X_k)\ge2.
\]
In particular, $\EN{n}{k}$ is not domestic whenever $k\ge2$ and
$n>2k$.
\end{proposition}

\begin{proof}
We first prove that every option $y$ of $X_k$ is a normal N-position.
If $y$ contains at least two zeros, it has between $k+1$ and $2k-1$
positive coordinates and is movable to a terminal position.

If exactly one zero appears, $y$ has $2k$ positive coordinates, and
its minimum positive value occurs at most $k$ times.  Indeed, if the
original coordinate equal to $1$ was reduced to zero, all coordinates
attaining the new positive minimum belong to the original coordinate
equal to $2$ and the other $k-1$ changed coordinates.  Otherwise, the
original coordinate equal to $1$ remains, and at most $k-1$ additional
coordinates can have become $1$.  After omitting the zero coordinate,
Lemma~\ref{ex:balanced-p} therefore gives $\G(y)>0$.

Suppose that $y$ has no zero, and let $a$ be its number of coordinates
equal to $1$.  If $a\ge2$, then $a\le k+1$, and at least $k-1\ge1$
coordinates still equal $3$.  Reduce one coordinate equal to $3$ to
zero and $k-1$ other coordinates exceeding $1$ to $1$.  There are
enough such coordinates because $2k+1-a\ge k$.  The resulting
position has $2k$ positive coordinates and at least $k+1$ coordinates
equal to $1$, so it is a normal P-position by
Lemma~\ref{ex:balanced-p}.  If $a=1$, the original coordinate equal
to $2$ was not changed, and all $k$ changed coordinates became $2$.
Thus
\[
  y=(1,2^{k+1},3^{k-1}).
\]
Reducing the coordinate equal to $1$ to zero and the $k-1$
coordinates equal to $3$ to $2$ gives $C_k$, a normal P-position.
This proves $\G(X_k)=0$.

There are, however, moves from $X_k$ to both $A_k$ and $D_k$.  For
the first, reduce one coordinate equal to $3$ to $1$ and $k-1$
other coordinates equal to $3$ to $2$.  For the second, reduce
the coordinate equal to $1$ to zero and $k-1$ coordinates equal to
$3$ to $2$.  Their mis\`ere values are $0$ and $1$, respectively,
by Lemmas~\ref{ex:misere-zero} and~\ref{ex:auxiliary-pairs}.
Consequently, $\Gm(X_k)\ge2$.  Adding $n-2k-1$ zero coordinates
does not change the game reachable from this position, and gives
the same obstruction in $\EN{n}{k}$.
\end{proof}

\begin{theorem}
\label{ex:classification}
Let $1\le k\le n$.  The game $\EN{n}{k}$ is pet if and only if
$n<2k$.  Each of the following three conditions is equivalent to
$k=1$ or $n\le2k$: the game is miserable; the game is tame; the game
is domestic.
\end{theorem}

\begin{proof}
If $n<2k$, every nonterminal position is movable to a terminal
position, by reducing $k$ positive coordinates to zero.  Hence its normal
value is positive, and the only positions of normal value $0$ are
the terminals, whose mis\`ere value is $1$.  Thus there is no
$(0,0)$-position, which implies that the game is pet by the
characterization in \cite{GH18}.

For $n=2k$, miserability was proved in \cite{GH18}.  More precisely,
for sorted positions its swap sets are
\[
  V_{0,1}=\{x:x_1=\cdots=x_{k+1}\in\{0,1\}\},
  \qquad
  V_{1,0}=\{x:h(x)=1\}.
\]
For $k=1$, the game is ordinary Nim, which is also miserable
\cite{GH18}.  These cases are therefore tame and domestic as well.
Conversely, Proposition~\ref{ex:obstruction} excludes domesticity,
and hence also tameness and miserability, in every remaining case.

Finally, if $n\ge2k$, append $n-2k$ zeros to $C_k$.
Lemma~\ref{ex:auxiliary-pairs} gives a $(0,0)$-position, so the game
is not pet.  This also covers ordinary Nim with at least two piles
and completes both equivalences.
\end{proof}

\section{Moore's Nim}
\label{sec:moore}

Recall that in Moore's game $\MN{n}{k}$ a move strictly reduces any set of between one and $k$ nonempty piles~\cite{M10}. We give a direct proof of the miserability result of~\cite{GH18}, since the description of its swap positions also gives the exact pet criterion.

\begin{proposition}\label{mo:classification}
The game $\MN{n}{k}$ is miserable for every $1\le k\le n$, and it is pet if and only if $k=n$. If $q$ denotes the number of nonempty piles, its swap sets are
\begin{align}
 V_{0,1}&=\{x:x_i\le1\text{ for all }i,\ q\equiv0\pmod{k+1}\},\label{mo:swap0}\\
 V_{1,0}&=\{x:x_i\le1\text{ for all }i,\ q\equiv1\pmod{k+1}\}.\label{mo:swap1}
\end{align}
\end{proposition}

\begin{proof}
First suppose that every coordinate is zero or one. A move decreases $q$ by any integer between $1$ and $\min(k,q)$. Induction gives $\G(x)=q\bmod(k+1)$; for $\Gm$, the residues zero and one are interchanged and all remaining residues retain their values. This proves the stated swap description on binary positions. A binary non-swap position has residue $r\in\{2,\ldots,k\}$ and can reach both swap sets by deleting $r$ or $r-1$ ones.

Now let $b\ge1$ be the number of coordinates at least two and let $s$ be the number of coordinates equal to one. If $b>k$, no move reaches a binary position. If $b\le k$, a move to a binary position must change all $b$ large piles; it may leave any of them equal to one or zero and may delete at most $k-b$ of the original ones. Hence the attainable numbers of ones form the integer interval
\begin{equation}\label{mo:interval}
 \bigl[\max(0,s-k+b),\ s+b\bigr].
\end{equation}
If its lower endpoint is positive, this interval contains $k+1$ consecutive integers. Otherwise, it contains both zero and one. It therefore contains numbers congruent to both zero and one modulo $k+1$.

Induct on the total number of tokens. At every nonbinary option the two SG values agree by induction. When $b>k$, all options are of this kind, so the two mex values at $x$ agree as well. When $b\le k$, the option set contains both swap types by~\eqref{mo:interval}; thus both mex computations contain zero and one, and their remaining values are identical. Again $\G(x)=\Gm(x)$, now with common value at least two. Consequently there are no nonbinary swap positions, and every non-swap position is movable to both swap sets or to neither. The game is miserable.

If $k=n$, every total between zero and $S-1$, where $S=\sum_i x_i$, is attainable in one move. Therefore $\G(x)=S$, and $\Gm$ is obtained by interchanging zero and one. This game is pet.

If $k<n$, take $x=(0^{n-k-1},2^{k+1})$. Every option either has at most $k$ positive coordinates and can be moved to the zero position, or has no additional zero and contains both ones and twos. In the latter case, reducing all remaining twos to ones gives the normal zero-position $(1^{k+1})$. Thus every option has positive normal SG value and $\G(x)=0$. Since $x$ is nonbinary, the equality already proved gives $\Gm(x)=0$. This $(0,0)$-position excludes petness.
\end{proof}

\section{Slow exact Nim}\label{se:section}

In slow exact Nim, denoted by $\SE{n}{k}$, a move decreases exactly
$k$ positive coordinates by one.  Thus, a position is terminal if and
only if fewer than $k$ coordinates are positive.  The normal and
mis\`ere versions of this game were studied in \cite{GHHC20}.  The
classification below concerns the game on all positions in $\NN^n$;
in particular, no restriction is imposed on the sum of the coordinates.

\begin{theorem}\label{se:classification}
Let $1\le k\le n$.  The game $\SE{n}{k}$ is pet if $k=1$ or $k=n$.
For every $2\le k<n$, it is not domestic.  Consequently, each of the
four properties pet, miserable, tame, and domestic holds for
$\SE{n}{k}$ if and only if $k=1$ or $k=n$.
\end{theorem}

We first dispose of the two elementary cases.  If $k=1$, each move
decreases $S(x)=\sum_{i=1}^n x_i$ by one, and every play has exactly
$S(x)$ moves.  If $k=n$, every nonterminal position has a unique
follower, obtained by decreasing all coordinates by one, and every
play has exactly $m(x)=\min_i x_i$ moves.  Therefore,
\begin{equation}\label{se:elementary}
\begin{aligned}
 (\G(x),\Gm(x))
   &=\bigl(S(x)\bmod 2,\,1-(S(x)\bmod 2)\bigr), && k=1,\\
 (\G(x),\Gm(x))
   &=\bigl(m(x)\bmod 2,\,1-(m(x)\bmod 2)\bigr), && k=n.
\end{aligned}
\end{equation}
All positions in these two cases are swap positions, so both games
are pet.

For the remaining cases, it is enough to exhibit one position that
violates domesticity.  For $k=2$, such a position is already provided
by the formulas of \cite[Corollary~1]{GHHC20}:
\begin{equation}\label{se:k2-witness}
  (\G(3,4,6),\Gm(3,4,6))=(0,3)
  \qquad\text{in }\SE{3}{2}.
\end{equation}
For completeness, its three followers have the following pairs,
also obtained from that corollary:
\[
\begin{array}{c|ccc}
 y &(2,3,6)&(2,4,5)&(3,3,5)\\ \hline
 (\G(y),\Gm(y))&(1,1)&(1,0)&(1,2).
\end{array}
\]
Thus the two mex operations give $\mex\{1\}=0$ and
$\mex\{0,1,2\}=3$, respectively.  We next obtain a uniform
obstruction for every $k\ge3$.

\subsection{A three-pile auxiliary game}\label{se:auxiliary}

Let $H$ be the game on three piles in which a move decreases by one
either two or three positive piles.  A position of $H$ is terminal
if and only if at most one pile is positive.  We denote by $h,h^{-}$ 
its normal and mis\`ere functions, with $h^{-}=1$ at terminals, and set
\[
 \Phi(a,b,c)=\bigl(h(a,b,c),h^{-}(a,b,c)\bigr).
\]
Since the order of the piles is immaterial, we always assume
$0\le a\le b\le c$.  Only the first three layers of this game will
be needed.

\begin{lemma}\label{se:auxiliary-layers}
Let $p=b\bmod2$.  For $0\le b\le c$,
\begin{equation}\label{se:layer0}
 \Phi(0,b,c)=(p,1-p).
\end{equation}
For $1\le b\le c$,
\begin{equation}\label{se:layer1}
 \Phi(1,b,c)=
 \begin{cases}
  (p,1-p),&c=b,\\
  (3-p,3-p),&c>b.
 \end{cases}
\end{equation}
For $2\le b\le c$,
\begin{equation}\label{se:layer2}
 \Phi(2,b,c)=
 \begin{cases}
  (p,1-p),&c=b,\\
  (1-p,p),&c=b+1,\\
  (p,p),&c\ge b+2.
 \end{cases}
\end{equation}
\end{lemma}

\begin{proof}
If the first coordinate is zero, the only possible move decreases
both remaining positive coordinates.  Hence every play has length
$b$, proving \eqref{se:layer0}, including the terminal case $b=0$.

We prove \eqref{se:layer1} by induction on $b+c$.  If $c=b$, each
follower has pair $(1-p,p)$: this follows from
\eqref{se:layer0} for moves involving the first pile, and from the
induction hypothesis for the move on the other two piles.  The
boundary case $b=c=1$ has the same pair at every follower.
Taking the two mex values gives $(p,1-p)$.

If $c>b$, the moves on the first and second piles and on the first
and third piles give pairs $(1-p,p)$ and $(p,1-p)$, respectively.
The move on all three piles repeats the first pair.  When $b\ge2$,
the remaining move gives $\Phi(1,b-1,c-1)=(2+p,2+p)$ by induction.
The mex values are therefore both $3-p$.  When $b=1$, the remaining
follower is $(0,1,c-1)$, up to reordering, and repeats one of the
two swap pairs.  Its mex values are both $2=3-p$, as required.

We now prove \eqref{se:layer2} by induction on $b+c$, using the
first two layers already established.  The four possible followers
of $(2,b,c)$ are, before reordering,
\[
 (1,b-1,c),\quad (1,b,c-1),\quad
 (2,b-1,c-1),\quad (1,b-1,c-1).
\]
let $d=c-b$.  The set of their pairs is given in the following
table; repeated pairs are listed only once:
\[
\begin{array}{c|l}
 \text{condition}&\text{pairs at the followers}\\ \hline
 d=0
   &\{(2+p,2+p),(1-p,p)\}\\
 d=1
   &\{(2+p,2+p),(p,1-p)\}\\
 d\ge2,\ b\ge3
   &\{(2,2),(3,3),(1-p,1-p)\}\\
 d\ge2,\ b=2
   &\{(2,2),(3,3)\}.
\end{array}
\]
The first, second, and fourth followers are evaluated by
\eqref{se:layer1}; the third is evaluated by induction when
$b\ge3$.  If $b=2$, that follower belongs to the first layer after
reordering, which gives precisely the boundary entries in the
table.  In the first two rows the two mex values are $(p,1-p)$
and $(1-p,p)$, respectively.  In the third row both are $p$.
In the last row $p=0$ and both mex values are zero.  This proves
\eqref{se:layer2}.
\end{proof}

\begin{corollary}\label{se:auxiliary-witness}
In the auxiliary game $H$,
\[
 \Phi(3,4,5)=(3,0).
\]
\end{corollary}

\begin{proof}
The followers of $(3,3,4)$, with repetitions omitted, are
$(2,2,4)$, $(2,3,3)$, and $(2,2,3)$.  By
Lemma~\ref{se:auxiliary-layers}, their pairs are $(0,0)$,
$(1,0)$, and $(1,0)$, respectively.  Hence
\[
 \Phi(3,3,4)=\bigl(\mex\{0,1\},\mex\{0\}\bigr)=(2,1).
\]
Together with the same lemma, this gives all four follower pairs
needed at $(3,4,5)$:
\[
\begin{array}{c|cccc}
 y &(2,3,5)&(2,4,4)&(3,3,4)&(2,3,4)\\ \hline
 \Phi(y)&(1,1)&(0,1)&(2,1)&(0,1).
\end{array}
\]
Consequently,
\[
 \Phi(3,4,5)
   =\bigl(\mex\{0,1,2\},\mex\{1\}\bigr)=(3,0).
\]
\end{proof}

\subsection{The obstruction for all remaining parameters}
\label{se:general-obstruction}

\begin{proposition}\label{se:uniform-witness}
For every $k\ge3$, the position
\begin{equation}\label{se:reservoir-position}
 z^{(k)}=
 \bigl(3,4,5,\underbrace{6,\ldots,6}_{k-2}\bigr)
\end{equation}
of $\SE{k+1}{k}$ satisfies
\[
 (\G(z^{(k)}),\Gm(z^{(k)}))=(3,0).
\]
\end{proposition}

\begin{proof}
Distinguish the first three piles of \eqref{se:reservoir-position}
and call the other $k-2$ piles auxiliary.  Each move omits exactly
one of the $k+1$ piles, and therefore decreases at least two of
the first three piles.  Their initial sum is $12$, so every play
has at most six moves.  After $t<6$ moves, every auxiliary pile
has at least $6-t>0$ tokens.  If six moves have been made, the sum
of the first three piles is at most $12-2\cdot6=0$; all three are
then empty, so the position is terminal.  In particular, every
auxiliary pile remains positive at every nonterminal position
reachable from $z^{(k)}$.

Project a reachable position onto its first three coordinates.
At a nonterminal position, every legal move projects to a move
of $H$: omitting one of the first three piles decreases the other
two, whereas omitting an auxiliary pile decreases all three.
Conversely, every legal move of $H$ lifts to a legal move of the
original game.  For a move on two of its piles, omit the third
and decrease all auxiliary piles; for a move on all three, omit
one auxiliary pile and decrease the others.  These constructions
are possible because $k-2\ge1$ and all auxiliary piles are
positive whenever the game is nonterminal.

Terminal positions correspond under the projection as well.
Before six moves, when the auxiliary piles are all positive,
the original game has fewer than $k$ positive piles precisely
when at most one of the first three piles is positive.  After
six moves all three distinguished piles are empty and both
positions are terminal.  Thus the projection preserves
terminality and gives exactly the same projected options at
every reachable nonterminal position.  Backward induction on
the finite game graph consequently identifies both the normal
and the mis\`ere values with those of $H$.  The assertion now
follows from Corollary~\ref{se:auxiliary-witness}.
\end{proof}

\begin{proof}[Proof of Theorem~\ref{se:classification}]
The pet cases were proved in \eqref{se:elementary}.  If $k=2<n$,
append $n-3$ zeros to the position in \eqref{se:k2-witness}.
If $3\le k<n$, append $n-k-1$ zeros to
\eqref{se:reservoir-position}.  An appended zero pile can never
be selected, so this operation preserves the entire graph of
reachable positions, as well as both functions.  We obtain a
$(0,3)$-position in the first case and a $(3,0)$-position in the
second.  Both are forbidden in a domestic game.  Since pet,
miserable, and tame games are domestic, all four properties fail
for every $2\le k<n$.
\end{proof}

\section{Slow Moore's Nim}\label{sm:section}

In the game $\SM{n}{k}$, a move decreases by one at least one and at
most $k$ positive coordinates. Throughout this section, an exponent attached
to a pile size denotes repetition: thus $(1^a,2^b,3^c)$ has $a$ piles of
size one, $b$ piles of size two, and $c$ piles of size three. A block with
exponent zero is omitted. Zero piles may be added or deleted without
changing the game from a position. We write $\mu=\Gm$ when only the mis\`ere
function is involved.

The positive part of the classification is known. The game is miserable
when $k=n$ or $k=n-1$; moreover, for nondecreasing coordinates its swap
sets are
\begin{equation}\label{sm:known-swaps}
\begin{array}{c|c|c}
 &V_{0,1}&V_{1,0}\\ \hline
 k=n &(0^{n-1},2j)&(0^{n-1},2j+1)\\
 k=n-1 &(a^{n-1},a+2j)&(a^{n-1},a+2j+1),
\end{array}
\qquad a,j\in\NN.
\end{equation}
Here and below, each displayed description of a set includes all
admissible values of its parameters. These statements were proved in
\cite{GH18,GHHC20}. For $k=1$, every move decreases the sum of the
coordinates by one, and hence
\begin{equation}\label{sm:k-one}
(\G(x),\Gm(x))=
\begin{cases}
(0,1),&\sum_i x_i\text{ is even},\\
(1,0),&\sum_i x_i\text{ is odd}.
\end{cases}
\end{equation}
We shall prove that the remaining games, with $2\le k\le n-2$, are
not domestic. The examples used in the proof are uniform in $k$.

We first record two elementary facts for positions with at most $k$
positive piles. In this case the upper bound on the number of piles
selected in a move imposes no restriction, and it continues to impose
none on subsequent play. Let $\mathcal U$ denote the auxiliary game on
finite multisets of positive integers in which any nonempty subset of
the piles may be decreased by one; zero piles are discarded. Its terminal
position is the empty multiset. By the $k=n$ case of
\eqref{sm:known-swaps} and the normal-play characterization in
\cite{GHHC20}, its mis\`ere P-positions are a single odd pile and the
positions with at least two piles, all of them even. In particular, these
facts apply to $\SM{n}{k}$ whenever the positive support has size at
most $k$.

\begin{lemma}\label{sm:unrestricted-one}
In $\mathcal U$, among positions whose piles have sizes at most three,
the positions with $\mu=1$ are exactly
\begin{equation}\label{sm:small-one-list}
\varnothing,\qquad (2),\qquad
(2^b,3)\ (b\ge1\text{ odd}),\qquad
(3^c)\ (c\ge3\text{ odd}),\qquad
(1,2^b)\ (b\ge2\text{ even}).
\end{equation}
Among positions of the form $(1^a,2^b,4)$, one has $\mu=1$ if and only if
\begin{equation}\label{sm:four-one-list}
(a,b)=(0,0),\qquad\text{or}\qquad a=1\text{ and }b\ge2\text{ is even}.
\end{equation}
\end{lemma}

\begin{proof}
Let $Q$ be the set in \eqref{sm:small-one-list}. There is no move between
two positions of $Q$. Indeed, for $(1,2^b)$ a move which replaces its
single unit pile by a newly created unit pile leaves an odd number of
twos. A move from $(2^b,3)$ to a position with a single unit pile and
no threes also leaves an odd number of twos. Finally, reducing all but
one of an odd number of threes produces an even number of twos. These
observations also exclude all other possible moves between the displayed
types. Every nonterminal position in $Q$ has a move to a mis\`ere
P-position: remove its unit pile, if present, or reduce its threes to
twos; from $(2)$, move to $(1)$.

To verify that there are no further positions with value one, consider
$x=(1^a,2^b,3^c)$ outside $Q$ and outside the mis\`ere P-set. We describe
a move from $x$ to $Q$. If $c=0$, a position with only unit piles can be
emptied. If $b$ is positive and even, retain one unit pile and remove
the others; the case of exactly one unit pile is already in $Q$. If
$b=1$, remove all unit piles, obtaining $(2)$. If $b\ge3$ is odd,
remove all unit piles and reduce one two, obtaining $(1,2^{b-1})$.
The cases $a=0,c=0$ were already excluded as terminal or P-positions.

Suppose now that $a,c>0$. If $b+c$ is even, retain one unit pile,
remove the others, and reduce all threes, obtaining $(1,2^{b+c})$.
If $b+c$ is odd and $b>0$, remove all original unit piles, reduce one
two and all threes, and obtain $(1,2^{b+c-1})$. If $b=0$ and $c\ge3$
is odd, remove all unit piles and obtain $(3^c)$; if $b=0,c=1$, also
reduce the three, obtaining $(2)$.

It remains to consider $a=0,c>0$. For $b=0$, the only case not already
excluded has $c\ge2$ even; reducing all but one three gives
$(2^{c-1},3)$. For $b>0$ and $b+c$ even, reduce all but one three,
obtaining $(2^{b+c-1},3)$; this is a nonempty move unless $x$ was
already in $Q$. For $b+c$ odd, reduce one two and all threes, obtaining
$(1,2^{b+c-1})$. These verifications, followed by induction on the sum
of the piles and the mex recursion, prove \eqref{sm:small-one-list}.

For \eqref{sm:four-one-list}, the single pile $(4)$ has value one.
When $a=0,b\ge1$, all piles are even and there are at least two of
them, so the value is zero. If $a>0$ and $b$ is odd, remove all unit
piles and reduce the four to three, obtaining $(2^b,3)$, whose value
is one. If $a>0,b=0$, removal of all unit piles gives $(4)$. If
$a\ge2$ and $b\ge2$ is even, removal of all but one unit pile gives
$N_b=(1,2^b,4)$.

It therefore suffices to prove $\mu(N_b)=1$ for even $b\ge2$, using
induction on the sum of the piles together with the preceding
exclusions. Removing its unit pile gives a P-position. A move preserving
the four cannot produce $(4)$ or another candidate in
\eqref{sm:four-one-list}: replacing the unit pile by a newly created
one would leave $b-1$ twos, an odd number. A move reducing the four
produces a position with exactly one three. By
\eqref{sm:small-one-list}, it could have value one only if there were
no unit piles and an odd number of twos. Having no unit piles forces
removal of the original unit pile and preservation of every two,
leaving the even number $b$. Thus no follower of $N_b$ has value one,
and its P-follower proves $\mu(N_b)=1$.
\end{proof}

The following boundary positions will be useful. In a game with
$k+1$ positive piles and move bound $k$, \eqref{sm:known-swaps} gives
\begin{equation}\label{sm:boundary-values}
\begin{split}
\mu(1^{k+1})=\mu(2^{k+1})=\mu(1^k,3)&=1,\\
\mu(1^k,2)=\mu(2^k,3)&=0.
\end{split}
\end{equation}
Also,
\begin{equation}\label{sm:mixed-odd-boundary}
\mu(1^a,3^c)=0
\quad\text{if }a+c=k+1,\quad a\ge1,\quad c\ge2.
\end{equation}
Indeed, these positions are normal P-positions by the all-odd case in
\cite{GHHC20}, and they are not swap positions in
\eqref{sm:known-swaps}. Miserability therefore implies that their
normal and mis\`ere values are both zero.

\begin{lemma}\label{sm:boundary-E}
Let $k\ge3$ be odd. For every odd $a$ with $1\le a\le k-2$, the
position
\[
E_a=(1^a,2,3^{k-a})
\]
has $\mu(E_a)=1$ in the game with move bound $k$.
\end{lemma}

\begin{proof}
let $c=k-a$, so that $c\ge2$ is even. A move removes $r$ unit piles,
reduces the two if $t=1$, and reduces $u$ threes, where
$t\in\{0,1\}$ and $1\le r+t+u\le k$. Its follower has multiplicities
\[
A=a-r+t,\qquad B=1-t+u,\qquad C=c-u
\]
of sizes one, two, and three, respectively.

If $r>0$, the follower has at most $k$ positive piles and at least
$c+1\ge3$ of them. Lemma~\ref{sm:unrestricted-one} excludes value one.
In fact, the type $(2^{\mathrm{odd}},3)$ would require
$r=a,t=0,u=c-1$, leaving the even number $c$ of twos. The type
$(1,2^{\mathrm{even}})$ would require $t=1,u=c,r=a$, changing all
$k+1$ piles, which is forbidden. The type consisting only of threes
would require $t=1,u=0$ and $a-r+1=0$, which is impossible.

If $r=0,t=0$, then $u\ge1$. From the follower, remove all $a$ unit
piles, reduce one two, and reduce all remaining threes. This gives
$(1,2^c)$ in $k+1-u\le k$ changes. If $r=0,t=1$, retain one unit
pile, remove the others, and reduce all remaining threes, again giving
$(1,2^c)$, now in $k-u\le k$ changes. In both cases the target has
value one by Lemma~\ref{sm:unrestricted-one}, so the follower does
not have value one. Finally, $E_a$ can remove all its unit piles and
reduce all its threes, using exactly $k$ changes and reaching the
P-position $(2^{c+1})$. The mex recursion proves the assertion.
\end{proof}

\begin{lemma}\label{sm:basic-P}
For every $k\ge2$, in $\SM{k+2}{k}$ one has
\[
\mu(1,2^{k+1})=\mu(1^{k+2})=0.
\]
\end{lemma}

\begin{proof}
Let $B=(1,2^{k+1})$. If its unit pile is removed and $s$ twos are
reduced, then $s\le k-1$; reducing a further $k-s$ twos gives
$(1^k,2)$, whose value is zero by \eqref{sm:boundary-values}. If the
unit pile is retained and $s\ge1$ twos are reduced, remove one of
the resulting unit piles and reduce all remaining twos except one.
This again gives $(1^k,2)$, using $k+1-s\le k$ changes. Every
follower of $B$ thus has a zero-valued follower, and $\mu(B)=0$.

A move from $1^{k+2}$ leaves $j$ unit piles for some
$2\le j\le k+1$. Removing $j-1\le k$ of these leaves the single
unit pile, whose mis\`ere value is zero. Hence every follower of
$1^{k+2}$ has positive value, proving the second equality.
\end{proof}

\begin{proposition}\label{sm:even-obstruction}
If $k\ge2$ is even, then in $\SM{k+2}{k}$ the position
$W=(2^{k+2})$ satisfies $\G(W)=0$ and $\Gm(W)\ge2$.
\end{proposition}

\begin{proof}
Set $Q=(1,1,2^k)$. Removing its two unit piles gives a zero-valued
position, namely $(2^k)$. We show that no follower of $Q$ has
mis\`ere value one. If neither unit pile is removed, at least one
two is reduced. If all twos are reduced, the follower is $1^{k+2}$,
whose value is zero by Lemma~\ref{sm:basic-P}. Otherwise, remove
one unit pile and reduce all remaining twos; this is legal and gives
$1^{k+1}$, whose value is one. If exactly one original unit pile is
removed, the follower has $k+1$ positive piles and at least one two;
reducing all its twos again gives $1^{k+1}$. If both original unit
piles are removed, the follower has exactly $k$ positive piles of
sizes one and two. None of these has value one by
\eqref{sm:small-one-list}, since $k$ is even. Consequently $\mu(Q)=1$.

The position $W$ has followers $(1,2^{k+1})$ and $Q$, of mis\`ere
values zero and one, respectively. Thus $\Gm(W)\ge2$. All its
coordinates are even, so the normal P-position characterization for
$n=k+2$ in \cite{GHHC20} gives $\G(W)=0$.
\end{proof}

\begin{proposition}\label{sm:odd-obstruction}
If $k\ge3$ is odd, then in $\SM{k+2}{k}$ the position
$W=(2,2,4^k)$ satisfies $\G(W)=0$ and $\Gm(W)\ge2$.
\end{proposition}

\begin{proof}
We shall use the positions
\[
F=(2^{k+2}),\qquad U=(2,2,3^k),\qquad
T=(1,1,2^{k-1},4),\qquad V=(2,2,3^{k-1},4).
\]
First, $\mu(F)=1$. Its followers have the form
$(1^a,2^{k+2-a})$, $1\le a\le k$. The follower with $a=1$ has
value zero by Lemma~\ref{sm:basic-P}. For $a\ge3$, removing one
unit pile and reducing all twos gives $1^{k+1}$ in at most $k$
changes. For $a=2$, removing both unit piles and reducing one two
gives $(1,2^{k-1})$ in three changes. These targets all have value
one, by \eqref{sm:boundary-values} or
Lemma~\ref{sm:unrestricted-one}. Hence no follower of $F$ has
value one, proving $\mu(F)=1$.

Next, $\mu(U)=0$. A follower of $U$ obtained by reducing $r$ twos and
$s$ threes is
\[
(1^r,2^{2-r+s},3^{k-s}),\qquad
0\le r\le2,\quad 1\le r+s\le k.
\]
Every such follower has a move to a position of value zero, as shown
in the following table. The last column gives the number of piles
changed in this further move.
\[
\begin{array}{c|c|c}
\text{case}&\text{target}&\text{number of changes}\\ \hline
r=0, s\ge1 &(1,2^{k+1})&k-s+1\\
r=1, s\le k-2 &(1^{s+1},3^{k-s})&s+2\\
r=1, s=k-1 &(2^k,3)&1\\
r=2, s\ge2 &(2^k)&k-s+2\\
r=2, s=0 &(1,3^k)&1\\
r=2, s=1 &(1^2,3^{k-1})&2
\end{array}
\]
All listed moves are legal, and their targets have value zero by
Lemma~\ref{sm:basic-P}, \eqref{sm:boundary-values},
\eqref{sm:mixed-odd-boundary}, or the description of $\mathcal U$.
Thus no follower of $U$ has value zero, proving $\mu(U)=0$.

We now prove $\mu(T)=1$. Removing its two unit piles gives
$(2^{k-1},4)$, a P-position in $\mathcal U$. Describe a move from
$T$ by the number $r\in\{0,1,2\}$ of unit piles removed, the
number $s$ of twos reduced, and $t\in\{0,1\}$ indicating whether
the four is reduced. Let $Z=(1^k,3)$, which has value one by
\eqref{sm:boundary-values}. If $r=t=0$, then $s\ge1$; from the
follower, remove one unit pile and reduce all remaining twos and
the four, obtaining $Z$ in $k+1-s\le k$ changes. If $r=1,t=0$,
reduce all remaining twos and the four, obtaining $Z$ in $k-s$
changes. If $r=0,t=1$, remove one unit pile and reduce all twos,
obtaining $Z$ in $k-s$ changes. If $r=t=1$, reduce all remaining
twos. Their number $k-1-s$ is positive, since $s=k-1$ would make
the original move illegal.

It remains to consider $r=2$. If $t=0$, the follower is
$(1^s,2^{k-1-s},4)$ with the odd positive support $k$, so it does
not have value one by \eqref{sm:four-one-list}. If $t=1$, the
follower has exactly one three and the odd positive support $k>1$;
\eqref{sm:small-one-list} again excludes value one. We have
therefore excluded value one for every follower of $T$, and its
P-follower proves $\mu(T)=1$.

Finally, we prove $\mu(V)=1$. Reducing its four gives $U$, whose value
is zero. A follower preserving the four is obtained by reducing
$r$ twos and $s$ threes, where $1\le r+s\le k$. It can move to
$T$ by reducing $2-r$ twos and its remaining $k-1-s$ threes,
using $k+1-r-s\in\{1,\ldots,k\}$ changes. It therefore does not
have value one.

A follower reducing the four has the form
\[
(1^r,2^{2-r+s},3^{k-s}),\qquad r+s+1\le k.
\]
For $r=0$, reduce all its threes to reach $F$. For $r=1,s\ge1$,
remove the unit pile and reduce all threes to reach $2^{k+1}$,
using $k-s+1\le k$ changes. For $r=1,s=0$, reduce one pile of
each of the three sizes to reach $E_1$ in three changes. For
$r=2$ and odd $s$, remove one unit pile and reduce $s-1$ twos,
reaching $E_s$. For $r=2$ and even $s$, remove one unit pile,
reduce all $s$ twos and one three, reaching $E_{s+1}$. In the last
two cases, $s\le k-3$ ensures both legality and the applicability
of Lemma~\ref{sm:boundary-E}. All these targets have value one.
Thus no follower of $V$ has value one, and $\mu(V)=1$ follows.

From $W$, reducing all $k$ fours gives $U$, while reducing $k-1$
of them gives $V$. These followers have mis\`ere values zero and
one, so $\Gm(W)\ge2$. Since all coordinates of $W$ are even,
\cite{GHHC20} gives $\G(W)=0$, as required.
\end{proof}

\begin{theorem}\label{sm:classification}
For $1\le k\le n$, the game $\SM{n}{k}$ is pet if and only if
$k=1$. It is miserable if and only if $k=1$ or $k\ge n-1$.
The same necessary and sufficient condition holds for being tame
and for being domestic.
\end{theorem}

\begin{proof}
Equation~\eqref{sm:k-one} proves the pet assertion for $k=1$.
For $k\ge2$, the position $(0^{n-2},2,2)$ has pair $(0,0)$:
its followers, after zero piles are discarded, are $(1,1)$ and
$(1,2)$, whose pairs are $(2,2)$ and $(3,3)$, respectively.
Thus none of these games is pet. The miserable cases $k=n$ and
$k=n-1$ are given by \eqref{sm:known-swaps} and the cited results.
For $2\le k\le n-2$, append $n-k-2$ zero piles to the obstruction
in Proposition~\ref{sm:even-obstruction} or
Proposition~\ref{sm:odd-obstruction}. Its pair is $(0,j)$ with
$j\ge2$, so the game is not domestic. The inclusions between the
four classes complete the proof.
\end{proof}

\section{Differences between the classes and examples}
\label{sec:differences}

Theorem~\ref{thm:classification} distinguishes three possibilities within the four Nim families: pet games; miserable but non-pet games; and games that are not domestic. The two intermediate differences in~\eqref{eq:inclusions} are empty for these families. We state the consequences explicitly, since interchanging the order of the classes would give impossible requests for examples.

\begin{corollary}\label{cor:domestic-not-pet}
Within each of the four families, the conditions ``domestic but not pet'', ``tame but not pet'', and ``miserable but not pet'' are equivalent. Their exact parameter ranges are as follows:
\begin{equation}\label{eq:domestic-not-pet}
\begin{array}{c|l}
\EN{n}{k}& n=2k\ \text{or}\ (k=1\text{ and }n>2),\\
\MN{n}{k}& k<n,\\
\SE{n}{k}& \text{no parameters},\\
\SM{n}{k}& 2\le k\le n\le k+1.
\end{array}
\end{equation}
\end{corollary}
\begin{proof}
Subtract the pet condition in Table~\ref{tab:classification} from the equivalent domestic, tame, and miserable conditions in the same row. The two alternatives in the first row of~\eqref{eq:domestic-not-pet} are disjoint. In the last row, $k\le n$ is the standing parameter restriction.
\end{proof}

\begin{example}\label{example:nonpet}
The game $\EN{4}{2}$ is domestic, tame, and miserable, but it is not pet: the position $(2,2,2,2)$ has pair $(0,0)$. The same distinction occurs in $\MN{3}{2}$ at $(2,2,2)$ and in $\SM{2}{2}$ at $(2,2)$. There is no such example in slow exact Nim, since every domestic game in that family is pet. More generally, witnesses for all nonempty rows of~\eqref{eq:domestic-not-pet} are, respectively, $(2^{2k})$ or a zero-padded $(2,2)$; a zero-padded $(2^{k+1})$; and a zero-padded $(2,2)$.
\end{example}

\begin{corollary}\label{cor:empty-differences}
Among the four Nim families there are no domestic but non-tame games, no domestic but non-miserable games, and no tame but non-miserable games. There is no tame but non-domestic impartial game of any kind. Likewise, a miserable but non-tame game, a miserable but non-domestic game, or a pet game failing any of the other three properties is impossible.
\end{corollary}
\begin{proof}
The first assertion follows from the last sentence of Theorem~\ref{thm:classification}. The remaining assertions follow from~\eqref{eq:inclusions}, independently of any Nim rules.
\end{proof}

For completeness, Table~\ref{tab:differences} summarizes these class differences. Here ``all impartial games'' means locally finite acyclic impartial games, as throughout the paper.

\begin{table}[htbp]
\centering\small
\caption{Class differences. The nonempty difference in the second row has the exact ranges in~\eqref{eq:domestic-not-pet}.}
\label{tab:differences}
\begin{tabular}{@{}lll@{}}
\toprule
Property & In the four Nim families & Among all impartial games\\
\midrule
Pet & Table~\ref{tab:classification} & possible\\
Domestic but not pet & Corollary~\ref{cor:domestic-not-pet} & possible\\
Tame but not pet & same ranges & possible\\
Miserable but not pet & same ranges & possible\\
Domestic but not tame & impossible & possible\\
Domestic but not miserable & impossible & possible\\
Tame but not miserable & impossible & possible\\
Not domestic & complement of the domestic column & possible\\
\bottomrule
\end{tabular}
\end{table}

\subsection{Small examples outside the four families}

The strict inclusions in~\eqref{eq:inclusions} are discussed in~\cite{GH18}. The following explicit finite games make the two distinctions absent from our Nim families directly verifiable. Begin with positions $t,a,b,c,d$ whose options and SG pairs are given in the first five rows of Table~\ref{tab:finite}. The last two rows describe alternative extensions; they are not to be included simultaneously when classifying the tame example.

\begin{table}[htbp]
\centering
\caption{Finite-game examples. Every listed option precedes its position.}
\label{tab:finite}
\begin{tabular}{@{}ccc@{}}
\toprule
Position & Options & $(\G,\Gm)$\\
\midrule
$t$ & $\varnothing$ & $(0,1)$\\
$a$ & $\{t\}$ & $(1,0)$\\
$b$ & $\{t,a\}$ & $(2,2)$\\
$c$ & $\{b\}$ & $(0,0)$\\
$d$ & $\{c\}$ & $(1,1)$\\
$p$ & $\{t,c\}$ & $(1,2)$\\
$q$ & $\{t,b,c,d\}$ & $(3,3)$\\
\bottomrule
\end{tabular}
\end{table}

\begin{example}[Domestic but not tame]\label{example:domestic-nontame}
Take the game on $\{t,a,b,c,p\}$. Its pairs are $(0,1)$, $(1,0)$, $(2,2)$, $(0,0)$, and $(1,2)$, as obtained successively from the mex recursions. No forbidden domestic pair occurs, but the pair at $p$ excludes tameness. Hence this game is also domestic but not miserable and domestic but not pet. It does not belong to any of the four Nim families.
\end{example}

\begin{example}[Tame but not miserable]\label{example:tame-nonmiserable}
Take instead the game on $\{t,a,b,c,d,q\}$. Every position is a swap position or has equal normal and \misere\ SG values, so the game is tame. However, the non-swap position $q$ has an option $t\in V_{0,1}$ and no option in $V_{1,0}$, since $a$ is not an immediate option of $q$. It is therefore not miserable. It remains domestic, as every tame game must, and it is not pet because $c$ has pair $(0,0)$.
\end{example}

The game on $\{t,a,b,c\}$ is miserable but not pet: the only non-swap positions are $b$, which reaches both swap types, and $c$, which reaches neither. This also gives a four-position example for the first strict inclusion in~\eqref{eq:inclusions}. In contrast, no modification of these examples could make a tame game non-domestic without violating the definition of tame.

\section{Concluding remarks}
\label{sec:conclusion}

The four families exhibit only three of the possible levels in the hierarchy: pet, miserable but not pet, and non-domestic. Ordinary Moore's Nim never leaves the domestic class, while its slow version does so as soon as $2\le k\le n-2$. For ordinary exact Nim the corresponding threshold is $n>2k$, with the necessary exception of classical Nim, $k=1$. Slow exact Nim has a different behavior: every case $2\le k<n$ is non-domestic, including the family with only one pile omitted at each move.

The negative statements follow from positions of uniformly bounded pile size: at most three for ordinary exact Nim, at most six for slow exact Nim, and at most four for slow Moore's Nim. The number of piles varies with $k$, but the local mex calculations and the response constructions used in the proofs do not rely on testing a finite list of values of $k$. The results thus give necessary and sufficient membership criteria even when a general formula for either SG function is not used.

The known positive results of~\cite{GH18,GHHC20}, together with the uniform obstructions proved above, yield the complete parameter classification. In particular, the differences between the unrestricted classes of impartial games remain visible in finite examples, but the intermediate differences disappear in all four Nim families considered here.

\end{document}